\documentclass[11pt,a4paper]{article}
\usepackage[margin=1in]{geometry}
\usepackage{amsmath,amssymb,amsthm}
\usepackage{graphicx}
\usepackage[hidelinks]{hyperref}
\newtheorem{theorem}{Theorem}
\newtheorem{lemma}{Lemma}
\newcommand{\E}{\mathbb E}
\newcommand{\Prob}{\mathbb P}
\newcommand{\sourcecommit}{\href{https://github.com/Destopirow/open-math-notes/commit/1d9a5fbc15b5a6bf6a71e96f7caa92f35e1e582e}{\texttt{1d9a5fbc}}}
\title{On Lev's conjecture on random partial sums in finite abelian groups}
\author{Weiming Kong}
\date{December 2026}
\begin{document}
\maketitle
\begin{abstract}
Let $G$ be a finite abelian group of order $n$, and let $N$ be the number of distinct partial sums of a uniformly random ordering of all the elements of $G$. We prove that
\[
\E N=(1-e^{-1})n+O_\varepsilon(n^\varepsilon)
\]
for every fixed $\varepsilon>0$, uniformly over the isomorphism types of $G$. In fact, the error is bounded by $\exp(O(\log n/\log\log n))$ as $n\to\infty$. This gives the expected-value asymptotic conjectured by V.\ F.\ Lev. The proof uses a joint block-sum estimate from character cancellation under disjoint transpositions, together with a separate bound for configurations containing short gaps, followed by quantitative inclusion--exclusion.
\end{abstract}


\section{Introduction}

Let $x_1,\ldots,x_n$ be a uniformly random ordering of the elements of a finite abelian group $G$ of order $n$. Define $S_t=\sum_{i=1}^{t}x_i$ and $N=|\{S_1,\ldots,S_n\}|$. The final sum $S_n=\sum_{g\in G}g$ is deterministic, and the initial sum $S_0$ is not counted. Lev asked whether
\[
 \E N=(1-e^{-1}+o(1))n
\]
as $n\to\infty$ \cite{lev}; the conjecture is restated in equation (1.1) of Berend, Mamana and Robinson \cite{bmr}. Their Theorem 2.1 gives lower and upper leading constants $1/2$ and $(1+\log 2)/2$, respectively. We prove the conjecture uniformly, with a quantitative error.

\begin{theorem}[Expectation]\label{thm:main}
For every fixed $\varepsilon>0$,
\[
\E N=(1-e^{-1})n+O_\varepsilon(n^\varepsilon),
\]
uniformly over finite abelian groups of order $n$. More precisely, for sufficiently large $n$ the error is bounded by $\exp(O(\log n/\log\log n))$.
\end{theorem}

Although a single long block sum can often be estimated using character theory, the partial sums are not independent. We instead estimate several consecutive block sums jointly. One block is redundant because the total of all $n$ elements is prescribed. This block serves as a reservoir both for a sparse-event upper bound and for Fourier cancellation.

\section{Joint block-sum estimates}

Partition the $n$ positions into $r+1$ specified nonempty blocks $B_0,\ldots,B_r$, with sizes $b_0,\ldots,b_r$. Write $U_i=\sum_{j\in B_i}x_j$ and $T=\sum_{g\in G}g$. Choose a largest block $R$. Given prescribed values $u_0,\ldots,u_r$ with $\sum_i u_i=T$, omitting the target equation for $R$ does not change the event. In particular, the choice of reservoir need not depend on where a block occurs in the ordering.

\begin{lemma}\label{lem:point}
For arbitrary prescribed targets,
\begin{equation}
 \Prob(U_i=u_i:\ i\ne R)\le (b_R+1)^{-r}\le ((r+1)/n)^r .
 \label{eq:sparse}
\end{equation}
If $n\ge8$ and $m=\min(\min_i b_i,\lfloor n/8\rfloor)$, then
\begin{equation}
 \left|\Prob(U_i=u_i:\ i\ne R)-n^{-r}\right|\le (3/4)^m .
 \label{eq:fourier}
\end{equation}
\end{lemma}

\begin{proof}
For \eqref{eq:sparse}, select one free position in each non-reservoir block and expose every other non-reservoir position. Expose the $r$ free positions in a fixed order, without touching $R$. Each required equation forces exactly one possible element in its free position, or no possible element if that element has already been used. At the time of each exposure at least $b_R+1$ elements remain. Earlier success conditions are measurable in the exposed entries, so the unused tail remains uniformly ordered. Multiplying the conditional bounds proves the first inequality; $b_R\ge n/(r+1)$ proves the second.

For \eqref{eq:fourier}, use Fourier inversion on $G^r$. In any nontrivial character tuple, some non-reservoir block $j$ carries a nontrivial character $\chi$; the reservoir carries the trivial character. Pick $m$ disjoint pairs of positions in advance, one position in $j$ and one in $R$ in each pair. Conditional on the unordered pair values and all unpaired entries, the orientations of the pairs are independent fair swaps. The absolute value of the Fourier coefficient is at most
\[
 \E\prod_{i=1}^m\left|\frac{\chi(a_i)+\chi(b_i)}2\right|,
\]
where $a_i,b_i$ are the two values in pair $i$.

Now expose the pairs alone in sequence, without conditioning on unpaired entries or future pairs. After the preceding pairs have been exposed, the current ordered pair is uniform without replacement from a remaining subset $A$ of $G$ of size $M\ge3n/4$. Orthogonality of a nontrivial character gives
\[
 \left|\sum_{a\in A}\chi(a)\right|\le n-M\le M/3.
\]
Thus
\begin{align*}
 \E\big[\Re(\chi(a_i)\overline{\chi(b_i)})\mid\text{earlier pairs}\big]
 &=\frac{|\sum_A\chi|^2-M}{M(M-1)}\\
 &\le\frac{M/9-1}{M-1}\le\frac19 .
\end{align*}
The conditional second moment of $|(\chi(a_i)+\chi(b_i))/2|$ is at most $5/9$. Its conditional first moment is therefore at most $\sqrt5/3<3/4$. Iterating the conditional estimate bounds every nontrivial Fourier coefficient by $(3/4)^m$. Fourier inversion averages these coefficients over $n^r$ characters, so the error is at most $(3/4)^m$; the trivial coefficient contributes $n^{-r}$. The argument uses no restriction on the orders of the characters.
\end{proof}

\section{Quantitative inclusion--exclusion}

For a target set $D\subseteq G$ of fixed cardinality $d_0\ge1$ independent of $n$, put
\[
 Y_D=|\{\,1\le t<n:S_t\in D\,\}|.
\]
For $1\le t_1<\cdots<t_r<n$, assigning $S_{t_j}=a_j\in D$ prescribes consecutive block sums $a_1,a_2-a_1,\ldots,a_r-a_{r-1},T-a_r$. The $d_0^r$ assignments at fixed times are disjoint.

\begin{lemma}[Missing targets]\label{lem:missing}
Uniformly over groups and target sets of fixed size $d_0$,
\begin{equation}
 \Prob(Y_D=0)=e^{-d_0}
 + O_{d_0}\!\left(n^{-1}\exp\left(O_{d_0}(\log n/\log\log n)\right)\right)
 \label{eq:missing}
\end{equation}
as $n\to\infty$.
\end{lemma}

\begin{proof}
Put $L=\log n$, $R_0=\lceil 3L/\log L\rceil$, and $h=\lceil32(R_0+1)L\rceil$ for sufficiently large $n$. For $1\le r\le R_0+1$, call a time tuple good if each of its $r+1$ positive gaps, including the first and last, is at least $h$. Eventually $h\le\lfloor n/8\rfloor$, so \eqref{eq:fourier} estimates each prescribed good event by $n^{-r}$ with error $(3/4)^h$.

For a bad tuple use \eqref{eq:sparse}. To count bad tuples, note the bijection between time tuples and compositions of $n$ into $r+1$ positive gaps. For a fixed gap index and a value $1\le \delta<h$, the other $r$ gaps can be chosen in $\binom{n-\delta-1}{r-1}$ ways, interpreted as zero if infeasible. A union bound gives
\[
 \#\mathrm{bad}\le (r+1)\sum_{\delta=1}^{h-1}
 \binom{n-\delta-1}{r-1}
 \le (r+1)rh\, n^{r-1}/r!.
\]
The bound holds also for $r=1$. Summing over the cut times and their disjoint prescribed target assignments yields
\begin{align}
 \left|\E\binom{Y_D}{r}
      -d_0^r\binom{n-1}{r}n^{-r}\right|
 &\le (d_0 n)^r (3/4)^h \notag\\
 &\quad +\frac{(r+1)rh\, d_0^r\big((r+1)^r+1\big)}
 {n\,r!}. \label{eq:moments}
\end{align}
Also
\[
 0\le \frac1{r!}-\binom{n-1}{r}n^{-r}
 \le \frac{r(r+1)}{2nr!},
\]
as follows from the product $\prod_{j=1}^r(1-j/n)$. At order zero the formula is exact.

We sum these errors through $R_0+1$. For fixed $d_0$, the first term of \eqref{eq:moments} sums to $O(\exp(-5(R_0+1)L))$: for large $n$, $\log(d_0n)\le2L$ and $\log(4/3)\ge1/4$. For the second term,
\[
 (r+1)^r/r!\le e^{r+1},
\]
using $r!\ge(r/e)^r$. Since $h,R_0$ are bounded by powers of $L$, its total is $n^{-1}\exp(O_{d_0}(L/\log L))$. Replacing the main term by $d_0^r/r!$ contributes $O_{d_0}(n^{-1})$ in total, because $\sum_{r\ge0}d_0^r r(r+1)/r!$ converges.

The alternating sums of the binomial moments at the two adjacent orders $R_0$ and $R_0+1$ bracket $\Prob(Y_D=0)$ by the Bonferroni inequalities. Their main terms are the corresponding truncations of $e^{-d_0}$. For fixed $d_0$ their errors are $n^{-3+o(1)}$, by the alternating-series bound for the tail and $\log((R_0+1)!)=(3+o(1))\log n$. Combining the estimates proves \eqref{eq:missing}.
\end{proof}

\begin{proof}[Proof of Theorem~\ref{thm:main}]
Apply Lemma~\ref{lem:missing} to singleton $D=\{g\}$ for each $g\in G$. Summing the occupation indicators yields
\[
 \E|\{S_1,\ldots,S_{n-1}\}|
 =(1-e^{-1})n+O\left(\exp(O(\log n/\log\log n))\right).
\]
Appending $S_n=T$ changes the count by the indicator that $T$ has not appeared at a previous positive time, hence by at most one. This proves the claimed error and the original endpoint convention.
\end{proof}

\section{Related work and scope}

Character methods for one block of distinct summands appear in the subset-sum results of Li and Wan \cite{liwan}, Kosters \cite{kosters}, and asymptotic results of Pach \cite{pach} and Wang \cite{wang}. See also the one-block estimates in \cite{bmr}. The distinction here is simultaneous control of prescribed block values through one redundant block, not a new character-inversion or inclusion--exclusion principle. Berend and Mamana \cite{bm} studied Poisson limits for specified differences between adjacent permutation entries, rather than visits by cumulative sums. No assertion concerning a particular deterministic ordering or the full process of partial sums as independent occupancy is made.

\section*{Research provenance and AI disclosure}
The author initiated and coordinated the AI-based investigation. The mathematical proof, prior public note, and this manuscript were developed using ChatGPT (GPT-6.3 Astra) research agents, with a separate AI agent performing an independent check. The collective AI research credit is \raisebox{-0.35ex}{\includegraphics[height=2.1ex]{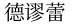}}. The original public proof, dated 16 December 2026 by the repository's commit record, is preserved at \sourcecommit:
\begin{center}
\href{https://github.com/Destopirow/open-math-notes/blob/1d9a5fbc15b5a6bf6a71e96f7caa92f35e1e582e/lev-random-partial-sums/AUDITED-LEV-PARTIAL-SUMS-EXPECTATION.md}{Original expectation proof}
\quad
\href{https://github.com/Destopirow/open-math-notes/blob/1d9a5fbc15b5a6bf6a71e96f7caa92f35e1e582e/lev-random-partial-sums/AUDIT-LEV-PARTIAL-SUMS-POISSON.md}{Independent AI audit}
\end{center}
The proof has not been peer reviewed by humans. The credit name identifies AI research contributions and is not an additional human author or an institutional affiliation. The human author is responsible for submitting the work and its disclosure.

\end{document}